\documentclass[11pt,a4paper]{article}

\usepackage[margin=2.5cm]{geometry}

\usepackage{amsmath,amssymb,amsthm}
\usepackage{setspace}
\usepackage{cite}
\newtheorem{theorem}{Theorem}[section]

\newtheorem{conjecture}[theorem]{Conjecture}
\newtheorem{problem}[theorem]{Problem}
\newtheorem{claim}{Claim}

\theoremstyle{definition}

\title{\Large $P_8$-Isolation of Connected Graphs}
\author{Manar Shreif$^{1,2}$}
\date{}

\begin{document}
\maketitle

\begingroup
\renewcommand{\thefootnote}{\arabic{footnote}}
\footnotetext[1]{KALMA Laboratory, Faculty of Sciences, Lebanese University, Beirut, Lebanon.}
\footnotetext[2]{LIRIS, UMR 5205, Universit\'e Claude Bernard Lyon 1, 69622 Villeurbanne Cedex, France.}
\endgroup
\begin{abstract}
Let $P_k$ denote the path of order $k$. The $P_k$-isolation number $\iota(G,P_k)$ of a graph $G$ is the minimum cardinality of a set $S\subseteq V(G)$ such that $G-N[S]$ contains no subgraph isomorphic to $P_k$. Recently, Liang and Wu established sharp upper bounds on $\iota(G,P_k)$ in terms of the number of edges for $k\in\{5,6,7\}$. They conjectured that for every integer $k\geq 8$, every connected graph $G$ with $m$ edges other than $C_{k+3}$ satisfies $\iota(G,P_k)\leq 2m/(k+4)$. In this paper, we settle the case $k=8$ by proving that every connected graph $G$ with $m$ edges other than $C_{11}$ satisfies $\iota(G,P_8)\leq m/6$.
\end{abstract}



\section{Introduction}
All graphs considered in this paper are finite, simple and undirected. Unless otherwise specified, we adopt the graph-theoretic terminology and notation of \cite{Bondy2008}, and follow \cite{CaroHansberg2017} for concepts related to graph isolation. For a graph $G$ with vertex set $V(G)$ and edge set $E(G)$, we denote its order and size by $n(G)=|V(G)|$ and $m(G)=|E(G)|$, respectively. For $S\subseteq V(G)$, let $G-S$ denote the subgraph induced by $V(G)\setminus S$, with the abbreviations $G-H$ for $G-V(H)$ whenever $H$ is a subgraph of $G$, and $G-u$ for $G-\{u\}$ whenever $u\in V(G)$. For two disjoint subsets $A,B\subseteq V(G)$, we denote by $e(A,B)$ the number of edges of $G$ with one endpoint in $A$ and the other in $B$. We denote by $P_k$, $C_k$ and $K_k$ the path, cycle and complete graph on $k$ vertices, respectively, and by $K_{1,k}$ the star on $k+1$ vertices. A cycle of length three is called a triangle. For two vertices $u,v$ of a connected graph $G$, the distance between $u$ and $v$ is the length of a shortest path joining them in $G$.

\smallskip

Given a vertex $v\in V(G)$, we denote its open and closed neighborhoods by $N_G(v)$ and $N_G[v]=N_G(v)\cup\{v\}$, respectively. The degree of $v$ is $d_G(v)=|N_G(v)|$, and the maximum degree of $G$ is denoted by $\Delta(G)$. A graph $G$ is said to be subcubic if $\Delta(G)\leq 3$. A vertex of degree one is called a leaf. The neighborhood notation extends to any subset $S\subseteq V(G)$ by setting $N_G(S)=\left(\bigcup_{v\in S}N_G(v)\right)\setminus S$ and $N_G[S]=N_G(S)\cup S$. Whenever the underlying graph is clear from the context, we omit the subscript $G$. A subset $D\subseteq V(G)$ satisfying $N_G[D]=V(G)$ is called a dominating set of $G$, and the minimum cardinality of such a set is the domination number $\gamma(G)$.

\smallskip 

As a generalization of domination, Caro and Hansberg \cite{CaroHansberg2017} introduced in 2017 the concept of isolation in graphs. Let $\mathcal{F}$ be a family of connected graphs. A subset $I\subseteq V(G)$ is called an $\mathcal{F}$-isolating set of $G$ if $G-N_G[I]$ contains no subgraph isomorphic to any member of $\mathcal{F}$. The $\mathcal{F}$-isolation number of $G$, denoted by $\iota(G,\mathcal{F})$, is the minimum cardinality of an $\mathcal{F}$-isolating set of $G$. When $\mathcal{F}=\{H\}$, we simply write $\iota(G,H)$ instead of $\iota(G,\{H\})$. In particular, $\iota(G,K_1)=\gamma(G)$. Since the introduction of graph isolation, several results concerning the isolation of paths have been obtained. As $P_2$ and $P_3$ are isomorphic to $K_2$ and $K_{1,2}$ respectively, some of these results were originally formulated in terms of other isolation parameters; see, for instance, \cite{CaroHansberg2017,HuangZhangJin2023,ZhangWu2021}. In what follows, we state these results using our notation for the $P_k$-isolation number.

\smallskip

The earliest bound on path isolation is due to Caro and Hansberg \cite{CaroHansberg2017}, who proved that if $G$ is a connected graph of order $n$ other than $K_2$ and $C_5$, then
\[
\iota(G,P_2)\leq \frac{n}{3}.
\]
In 2021, Zhang and Wu \cite{ZhangWu2021} showed that if $G$ is a connected graph of order $n$ with $G\notin\{P_3,C_3,C_6\}$, then
\[
\iota(G,P_3)\leq \frac{2n}{7}.
\]
The latter bound was independently obtained by Borg \cite{Borg2023} as a consequence of a more general result. Huang, Zhang and Jin \cite{HuangZhangJin2023} proved that if $G$ is a connected graph of order $n$ containing no $6$-cycle, or containing neither an induced $5$-cycle nor an induced $6$-cycle, then
\[
\iota(G,P_3)\leq \frac{n}{4},
\]
unless $G\in\{P_3,C_3,C_7,C_{11}\}$. Recently, Bartolo, Borg and Scicluna \cite{BartoloBorgScicluna2026} obtained the same bound for connected subcubic graphs containing no induced $6$-cycle, with the exception of twelve particular graphs.

Concerning the isolation of longer paths, Zhang and Wu \cite{ZhangWu2022} proved in 2022 that if $G$ is a connected graph of order $n$ other than $C_7$, then
\[
\iota(G,P_4)\leq \frac{n}{4}.
\]
In 2023, Chen and Xu \cite{ChenXu2023} showed that if $G$ is a connected graph of order $n$ other than $C_8$, then
\[
\iota(G,P_5)\leq \frac{2n}{9}.
\]
All the above bounds are sharp.

\smallskip

We next turn to upper bounds on $\iota(G,P_k)$ in terms of $m$. In 2025, El Zein and Shreif \cite{ElZeinShreif2025} proved that if $H$ is a connected graph with $\gamma(H)\geq 2$ and $G$ is a graph with $m$ edges, then
\[
\iota(G,H)\leq \frac{\gamma(H)m}{m(H)+\gamma(H)+1}.
\]
Since $\gamma(P_k)=\lceil \frac{k}{3}\rceil$, their result implies that for every integer $k\geq 4$,
\[
\iota(G,P_k)\leq \frac{\lceil \frac{k}{3}\rceil m}{k+\lceil \frac{k}{3}\rceil}.
\]
In the same paper, they posed the following problem.

\begin{problem}[\cite{ElZeinShreif2025}]
\label{prob:size}
Let $k\geq 5$ be an integer and let $G$ be a graph with $m$ edges. Determine a sharp upper bound on $\iota(G,P_k)$ in terms of $k$ and $m$.
\end{problem}

Recently, Liang and Wu \cite{LiangWu2026} answered Problem~\ref{prob:size} for connected graphs when $k\in\{5,6,7\}$. They proved that if $G$ is a connected graph with $m$ edges and $G\notin\{P_5,C_8\}$, then
\[
\iota(G,P_5)\leq \frac{2m}{9}.
\]
Moreover, for $k\in\{6,7\}$, they showed that if $G$ is a connected graph with $m$ edges other than $C_{k+3}$, then
\[
\iota(G,P_k)\leq \frac{2m}{k+4}.
\]
Both bounds are sharp. In view of these results, they proposed the following conjecture.

\begin{conjecture}[\cite{LiangWu2026}]
\label{conj:LiangWu}
Let $k\geq 8$ be an integer and let $G$ be a connected graph with $m$ edges. If $G\not\cong C_{k+3}$, then
\[
\iota(G,P_k)\leq \frac{2m}{k+4}.
\]
\end{conjecture}

In this paper, we settle the first unresolved case of Conjecture \ref{conj:LiangWu}, namely the case $k=8$. More precisely, we prove that every connected graph $G$ with $m$ edges other than $C_{11}$ satisfies 
\[
\iota(G,P_8)\leq \frac{m}{6}.
\]

As observed by Liang and Wu \cite[Observation~3.2] {LiangWu2026}, this bound is sharp, as witnessed by $C_{12}$ and $C_{11}^{+}$, where $C_{11}^{+}$ is obtained from $C_{11}$ by attaching a leaf to one of its vertices. Moreover, the exception $C_{11}$ is necessary, since
\[
\iota(C_{11},P_8)=2>\frac{11}{6}.
\]
Following the terminology used by Liang and Wu \cite{LiangWu2026}, let $r$ be a positive integer. An induced subgraph $H$ of $G$ is said to be $r$-pendant if $G-H$ is connected and
$1\leq e(V(H),V(G)\setminus V(H))\leq r.$
\section{Main Result}
\begin{theorem}\label{thm:main}
Let $G$ be a connected graph with $m$ edges. If $G\not\cong C_{11}$, then
\[
\iota(G,P_8)\leq\frac{m}{6}.
\]
\end{theorem}
\medskip
\begin{proof}
Suppose, to the contrary, that there exists a connected graph $G\not\cong C_{11}$ such that $\iota(G,P_8)>\frac{m(G)}{6}$. Among all such graphs, choose $G$ with the minimum number of vertices and, subject to this condition, with the minimum number of edges. Put $n=n(G)$, $m=m(G)$ and $\Delta=\Delta(G)$. Clearly, $G$ contains a copy of $P_8$, and hence $n\geq 8$ and $\Delta\geq 2$.

By the minimality of $G$, every connected graph $J\not\cong C_{11}$ with fewer vertices than $G$, or with the same number of vertices and fewer edges, satisfies $\iota(J,P_8)\leq \frac{m(J)}{6}$. Moreover, if $J_1,\ldots,J_t$ are the components of a graph $J$, then
\[
\iota(J,P_8)=\sum_{i=1}^{t}\iota(J_i,P_8).
\]

\smallskip

If $\Delta=2$, then $G$ is a path or a cycle. If $G=P_n$, choosing every eighth vertex along the path gives
\[
\iota(G,P_8)
\leq\left\lfloor\frac{n}{8}\right\rfloor
\leq\frac{n-1}{6}
=\frac{m}{6},
\]
a contradiction. If $G=C_n$, let $G=u_1u_2\ldots u_nu_1$. Put $t=\lceil \frac{n}{10}\rceil$ and let $D=\{u_{10j+1}:0\leq j\leq t-1\}$. By the choice of $D$, every component of $G-N_G[D]$ has order at most seven. Thus, $\iota(G,P_8)\leq |D|=t$. If $t=1$, then $n\geq8\geq6t$. If $t=2$, the exclusion $G\not\cong C_{11}$ gives $n\geq12=6t$. If $t\geq3$, then $n\geq10(t-1)+1=10t-9\geq6t.$
Hence,
\[
\iota(G,P_8)\leq t\leq\frac{n}{6}=\frac{m}{6},
\]
again a contradiction. Therefore $\Delta\geq3$.

\medskip

\begin{claim}\label{clm1}
$G$ does not contain a $2$-pendant $C_{11}$.
\end{claim}
\begin{proof}
Suppose that $H$ is a $2$-pendant $C_{11}$ in $G$ and put $G'=G-H$. Then, by the definition of $r$-pendant, $G'$ is connected.

First suppose that exactly two edges join $H$ to $G'$. Choose two
distinct vertices $x,y\in V(H)$ that include all endpoints in $H$
of these edges. If the joining edges share their endpoint in $H$,
choose any other vertex of $H$ for $y$. The closed neighborhoods of $x$ and $y$ along the cycle together contain at least four vertices. Consequently, deleting $N_G[\{x,y\}]$ leaves at most seven vertices of $H$ and removes both joining edges. Moreover, $m(G')=m-13$.

If $G'\not\cong C_{11}$, then by minimality,
\[
\iota(G,P_8)\leq 2 +\iota(G',P_8)
\leq 2+\frac{m-13}{6}<\frac{m}{6},
\]
a contradiction.

If $G'\cong C_{11}$, let $u\in V(G')\cap N_G(x)$ and choose $z\in V(G')$ at distance two from $u$ along $G'$. Since $u\in N_G(x)$ and $u\notin N_{G'}[z]$, removing $N_G[\{x,y,z\}]$ leaves at most seven vertices in each of $H$ and $G'$ and removes both joining edges. Thus, $\{x,y,z\}$ is a $P_8$-isolating set of $G$. Moreover, $m=11+2+11=24$. Hence,
\[
\iota(G,P_8)\leq 3<\frac{m}{6},
\]
again a contradiction.

\smallskip

Now suppose that exactly one edge $ab$ joins $H$ to $G'$, where $a\in V(H)$ and $b\in V(G')$. $G'$ is connected and $m(G')=m-12$. Choose $a_1\in V(H)$ at distance two from $a$ along $H$. Then removing $N_G[\{a,a_1\}]$ leaves exactly six vertices in $H$ and removes the joining edge $ab$.

If $G'\not\cong C_{11}$, then by the minimality of $G$,
\[
\iota(G,P_8)\leq 2+\iota(G',P_8)
\leq 2+\frac{m-12}{6}=\frac{m}{6},
\]
a contradiction.

If $G'\cong C_{11}$, choose $b_1\in V(G')$ at distance two from $b$ along $G'$. Since $b\in N_G(a)$ and $b\notin N_{G'}[b_1]$, removing $N_G[\{a,a_1,b_1\}]$ leaves exactly six vertices in $H$ and seven vertices in $G'$. Moreover, $m=11+1+11=23$. Hence,
\[
\iota(G,P_8)\leq 3<\frac{23}{6}=\frac{m}{6},
\]
again a contradiction. This proves Claim \ref{clm1}.
\end{proof}

\medskip

\begin{claim}\label{clm2}
No vertex of $G$ has two leaf neighbors.
\end{claim}
\begin{proof}
Suppose that $a$ and $b$ are two leaves of $G$ having a common neighbor $u$. Let $G'=G-a$. Then $G'$ is connected and $m(G')=m-1$. Since $b$ is a leaf of $G'$, we have $G'\not\cong C_{11}$.

Let $I'$ be a minimum $P_8$-isolating set of $G'$. We show that $I'$ is also a $P_8$-isolating set of $G$.

If $u\in N_{G'}[I']$, then $a$ is either removed or isolated in $G-N_G[I']$. Since $G'-N_{G'}[I']$ contains no copy of $P_8$, neither does $G-N_G[I']$.

Suppose now that $u\notin N_{G'}[I']$. Since $b$ is a leaf of $G'$ adjacent to $u$, we have $b\notin N_{G'}[I']$. Suppose that $G-N_G[I']$ contains a copy $P$ of $P_8$. Since $G'-N_{G'}[I']$ is $P_8$-free, we have $a\in V(P)$. Moreover, since $a$ is a leaf of $G$, it is an end vertex of $P$
and $au\in E(P)$. Clearly, $b\notin V(P)$, since otherwise $P$ would be the path $aub$. Hence, replacing $a$ by $b$ in $P$ yields a copy of $P_8$ in $G'-N_{G'}[I']$, a contradiction.

Thus, $I'$ is a $P_8$-isolating set of $G$. By the minimality of $G$,
\[
\iota(G,P_8)\leq \iota(G',P_8)
\leq \frac{m-1}{6}<\frac{m}{6},
\]
a contradiction. This proves Claim \ref{clm2}.
\end{proof}

\medskip

\begin{claim}\label{clm3}
$G$ contains no triangle with two vertices of degree two.
\end{claim}
\begin{proof}
Suppose that $G$ contains a triangle $uab$ such that $d_G(a)=d_G(b)=2$. Let $G'=G-ub$. Then $G'$ is connected and $m(G')=m-1$. Since $b$ is a leaf of $G'$, we have $G'\not\cong C_{11}$.

Let $I'$ be a minimum $P_8$-isolating set of $G'$. Suppose that $G-N_G[I']$ contains a copy $P$ of $P_8$. Since $N_{G'}[I']\subseteq N_G[I']$ and $G'-N_{G'}[I']$ is $P_8$-free, we have $ub\in E(P)$. Hence, $u,b\notin N_G[I']$. Moreover, since $N_G(a)=\{u,b\}$, we have $a\notin N_G[I']$.

If $a\notin V(P)$, then replacing the edge $ub$ by the path $uab$ yields a copy of $P_9$ in $G'-N_{G'}[I']$, a contradiction.

Suppose now that $a\in V(P)$. Since $d_G(a)=d_G(b)=2$ and $ub\in E(P)$, the vertices $u,b,a$ occur consecutively in $P$, with $a$ being an end vertex of $P$. Replacing the path $uba$ by the path $uab$ yields a copy of $P_8$ in $G'-N_{G'}[I']$, again a contradiction.

Thus, $I'$ is a $P_8$-isolating set of $G$. By the minimality of $G$,
\[
\iota(G,P_8)\leq \iota(G',P_8)\leq \frac{m-1}{6}<\frac{m}{6},
\]
a contradiction. This proves Claim~3.
\end{proof}

\medskip

Let $w$ be an arbitrary vertex of degree $\Delta$ in $G$ and let $G'=G-N_G[w]$. Let $H$ be a component of $G'$. Since $G[N_G[w]]$ is connected and every other component of $G'$ has an edge joining it to $N_G[w]$, the graph $G-H$ is connected. Thus, by Claim \ref{clm1}, if $H\cong C_{11}$, then $e(V(H),N_G[w])\geq 3$.

Put $r(w)=m\big(G[N_G[w]]\big)+e\big(N_G[w],V(G')\big).$ We show that $r(w)\leq 5$. Let $\mathcal{H}^C$ be the set of components of $G'$ isomorphic to $C_{11}$ and put $h=|\mathcal{H}^C|$. Let $G''=G'-\bigcup_{H\in\mathcal{H}^C}H.$
Then $m(G'')=m-r(w)-11h$. Since no component of $G''$ is isomorphic to $C_{11}$, by the minimality of $G$ and the additivity of the $P_8$-isolation number over components, we have
\[
\iota(G'',P_8)\leq \frac{m-r(w)-11h}{6}.
\]
Moreover, since $\iota(C_{11},P_8)=2$, we have
\begin{equation}\label{eq1}
\begin{aligned}
\iota(G,P_8)
&\leq 1+\iota(G',P_8)\\
&=1+2h+\iota(G'',P_8)\\
&\leq 1+2h+\frac{m-r(w)-11h}{6}\\
&=\frac{m+6-r(w)+h}{6}.
\end{aligned}
\end{equation}

Since every member of $\mathcal{H}^C$ has at least three edges joining it to $N_G[w]$, we have $r(w)\geq \Delta+3h\geq 3+3h$. If $h\geq 2$, then by \eqref{eq1},
\[
\iota(G,P_8)\leq \frac{m+3-2h}{6}<\frac{m}{6},
\]
a contradiction. Thus, $h\in\{0,1\}$.

Suppose first that $h=1$. Let $H$ be the unique component of $G'$ isomorphic to $C_{11}$. If $r(w)\geq 7$, then by \eqref{eq1},
\[
\iota(G,P_8)\leq \frac{m+7-r(w)}{6}\leq \frac{m}{6},
\]
a contradiction. Since $r(w)\geq \Delta+3\geq 6$, we have $r(w)=6$. Consequently, $\Delta=3$, $G\big[N_G[w]\big]\cong K_{1,3}$ and exactly three edges join $H$ to $N_G[w]$. Moreover, since $G$ is connected, $G'=H$ and hence $m=11+6=17$. Let $N_G(w)=\{a,b,c\}$. Since $\Delta=3$, each of $a,b$ and $c$ has at most two neighbors in $H$. Moreover, the three edges joining $H$ to $N_G[w]$ have distinct endpoints in $H$, since every vertex of $H$ has degree two in $H$. Suppose that some vertex of $N_G(w)$ has two neighbors in $H$. Without loss of generality, let $a$ be such a vertex and let $x,y$ be its neighbors in $H$. Since $|N_H[x]\cup N_H[y]|\leq 6$, there exists a vertex $z\in V(H)\setminus (N_H[x]\cup N_H[y])$. Then removing $N_G[\{a,z\}]$ leaves exactly six vertices in $H$ and removes both $a$ and $w$. Since exactly one edge joins $\{b,c\}$ to $V(H)$, every component of $G-N_G[\{a,z\}]$ has order at most seven. Hence,
\[
\iota(G,P_8)\leq 2<\frac{17}{6}=\frac{m}{6},
\]
a contradiction. Thus, each of $a,b$ and $c$ has exactly one neighbor in $H$. Let $x$ be the neighbor of $a$ in $H$ and choose $z\in V(H)$ at distance five from $x$ along $H$. Then removing $N_G[\{a,z\}]$ leaves in $H$ two vertex-disjoint paths of orders three and four. Moreover, since $b$ and $c$ are nonadjacent and each has exactly one neighbor in $H$, every component of $G-N_G[\{a,z\}]$ has order at most six. Hence,
\[
\iota(G,P_8)\leq 2<\frac{17}{6}=\frac{m}{6},
\]
again a contradiction.

Suppose now that $h=0$. If $r(w)\geq 6$, then by \eqref{eq1},
\[
\iota(G,P_8)\leq \frac{m+6-r(w)}{6}\leq \frac{m}{6},
\]
a contradiction. Therefore, $r(w)\leq 5$.

\smallskip

Clearly, $\Delta\leq r(w)\leq 5$. Suppose that $\Delta=5$. Then $G\big[N_G[w]\big]\cong K_{1,5}$ and no edge joins $N_G[w]$ to $G-N_G[w]$. The connectivity of $G$ implies that $G\cong K_{1,5}$, contradicting the fact that $n\geq 8$.

Suppose now that $\Delta=4$. Since $n\geq 8$ and $G$ is connected, at least one edge joins $N_G[w]$ to $G-N_G[w]$. The inequality $r(w)\leq 5$ implies that $G\big[N_G[w]\big]\cong K_{1,4}$ and exactly one edge joins $N_G[w]$ to $G- N_G[w]$. Thus, $w$ has three leaf neighbors, a contradiction to Claim \ref{clm2}. Therefore, $\Delta=3$.

Since $w$ was chosen arbitrarily, it follows from the preceding arguments that $r(v)\leq 5$ for every vertex $v$ of degree three in $G$. Let $v$ be a vertex of degree three in $G$ and let $N_G(v)=\{a,b,c\}$. The connectivity of $G$ together with the fact that $n\geq 8$ implies that at least one edge joins $N_G[v]$ to $G- N_G[v]$. Hence, $G[N_G(v)]$ contains at most one edge.

Suppose that $G[N_G(v)]$ contains an edge, say $ab$. Since $r(v)\leq 5$, exactly one edge joins $N_G[v]$ to $G-N_G[v]$. If this edge is incident with $c$, then $d_G(a)=d_G(b)=2$. Thus, $vab$ is a triangle with two vertices of degree two, a contradiction to Claim \ref{clm3}.

Hence, we may assume that $ax$ is the unique edge joining $N_G[v]$ to $G-N_G[v]$, where $x\in V(G)\setminus N_G[v]$. Then $d_G(a)=3$, $d_G(b)=2$ and $d_G(c)=1$. As $N_G(a)=\{v,b,x\}$, we have $r(a)=4+d_G(x).$ On the other hand, $d_G(a)=3$ implies that $r(a)\leq 5$. Thus, $d_G(x)=1$. Consequently, since $G$ is connected, we have $V(G)=\{v,a,b,c,x\}$, contradicting the fact that $n\geq 8$. 

Therefore, $N_G(v)$ is an independent set. Hence, $r(v)=3+\sum_{u\in N_G(v)}(d_G(u)-1)\leq 5.$ If none of the neighbors of $v$ is a leaf, then $r(v)\geq 3+3=6$, a contradiction. Thus, $v$ has at least one leaf neighbor. By Claim \ref{clm2}, $v$ has exactly one leaf neighbor. Without loss of generality, suppose that $a$ is a leaf. Since $r(v)\leq 5$ and $d_G(b),d_G(c)\geq 2$, we have $d_G(b)=d_G(c)=2$.

Thus, every vertex of degree three in $G$ is adjacent to exactly one leaf and two vertices of degree two.

Let $L$ be the set of leaves of $G$ and put $T=G-L$. Since $\Delta=3$, we have $|L|\geq 1$. Moreover, since every vertex of degree three in $G$ has exactly one leaf neighbor, we have $\Delta(T)\leq 2$. Since $T$ is connected, $T$ is either a path or a cycle.

Let $D\subseteq V(T)$ be such that every component of $T-N_T[D]$ has order at most five. We show that $D$ is a $P_8$-isolating set of $G$. Suppose that $G-N_G[D]$ contains a copy $P$ of $P_8$. Since every leaf of $G$ belonging to $P$ is an end vertex of $P$, we have $|V(P)\cap L|\leq 2$. Thus, $P-L$ is a path of order at least six in $T-N_T[D]$, a contradiction.

We now distinguish two cases.

\smallskip

\noindent\textbf{Case 1.} $T$ is a path.

\noindent Let $T=u_1u_2\ldots u_s$ and put $D=\{u_{6j}:1\leq j\leq \lfloor \frac{s}{6}\rfloor\}$. By the choice of $D$, every component of $T-N_T[D]$ has order at most five. Thus, $D$ is a $P_8$-isolating set of $G$. Moreover, as $|L|\geq 1$, we have $m=s-1+|L|\geq s$. Hence,
\[
\iota(G,P_8)\leq |D|=\left\lfloor\frac{s}{6}\right\rfloor\leq \frac{s}{6}\leq \frac{m}{6},
\]
a contradiction.

\smallskip

\noindent\textbf{Case 2.} $T$ is a cycle.

\noindent Let $T=u_1u_2\ldots u_qu_1$ and put $\ell=|L|$. Then $n=m=q+\ell$.

Suppose first that $q\leq 5$. Every path in $G$ contains at most two leaves and hence has order at most $q+2\leq 7$. Thus, $G$ is $P_8$-free, a contradiction.

If $6\leq q\leq 8$, then removing $N_T[u_1]$ leaves a path of order $q-3\leq 5$. Thus, $\{u_1\}$ is a $P_8$-isolating set of $G$. Hence,
\[
\iota(G,P_8)\leq 1\leq \frac{m}{6},
\]
a contradiction.

Therefore, $q\geq 9$. Put $t=\lceil \frac{q}{8}\rceil$ and let $D=\{u_{8j+1}:0\leq j\leq t-1\}$. By the choice of $D$ and the fact that $8(t-1)<q\leq 8t$, every component of $T-D$ has order at most seven. Thus, every component of $T-N_T[D]$ has order at most five. Hence, $D$ is a $P_8$-isolating set of $G$.

If $t\geq 3$, then the inequalities $q\geq 8t-7$ and $\ell\geq 1$ imply that $m=q+\ell\geq 8t-6\geq 6t$. Hence,
\[
\iota(G,P_8)\leq |D|=t\leq \frac{m}{6},
\]
a contradiction.

It remains to consider the case where $t=2$. If $m\geq 12$, then
\[
\iota(G,P_8)\leq |D|=2\leq \frac{m}{6},
\]
a contradiction. Thus, $m\leq 11$. Let $u$ be a vertex of $T$ having a leaf neighbor in $G$. Then $d_G(u)=3$. As $n=m\leq 11$, removing $N_G[u]$ leaves exactly $n-4\leq 7$ vertices in $G$. Hence, $\{u\}$ is a $P_8$-isolating set of $G$ and
\[
\iota(G,P_8)\leq 1<\frac{m}{6},
\]
again a contradiction. This completes the proof.
\end{proof}
\section{Final Remarks}
Theorem \ref{thm:main} confirms Conjecture \ref{conj:LiangWu} for $k=8$. Together with the results of Liang and Wu \cite{LiangWu2026}, this establishes the proposed bound for every $k\in\{5,6,7,8\}$, subject to the corresponding
exceptions.

It remains to determine whether the conjectured
bound holds for larger values of $k$.

\begin{problem}
Determine all integers $k\geq 9$ for which
Conjecture \ref{conj:LiangWu} holds.
\end{problem}

\end{document}